\documentclass[12pt]{article}
\usepackage[T1]{fontenc}
\usepackage{amsmath,amssymb,amsthm}
\usepackage{booktabs}
\usepackage[margin=1in]{geometry}
\usepackage{hyperref}
\usepackage{graphicx}
\newtheorem{theorem}{Theorem}
\newtheorem{lemma}[theorem]{Lemma}
\newcommand{\R}{\mathbb R}
\newcommand{\abs}[1]{\lvert #1\rvert}

\title{A Certified One-Parameter Family of Seven Mutually Touching Infinite Cylinders}

\author{S\'andor Boz\'oki, Viktor V\'{\i}gh, Lajos R\'onyai, Tsung-Lin Lee}
\date{}
\begin{document}
\maketitle
\begin{abstract}
We certify a regular real-analytic one-parameter family of seven pairwise tangent infinite unit cylinders for angles between the first two oriented axes from $0.001^\circ$ through $179.999^\circ$. We use the sum-of-squares direction normalization of the June 2014 preprint of Boz\'oki, Lee and R\'onyai. A chain of parametric Krawczyk boxes gives existence, local uniqueness, and nonsingularity throughout the interval. At a common parameter endpoint, an enclosure of one box's solution lies strictly inside the other box's uniqueness domain. We provide the witnesses, an adaptive continuation program, and a separate checker that performs the enclosure calculations using only integer and rational arithmetic from the Python standard library.
\end{abstract}

\section{Historical background and related work}
Littlewood posed the existence question for seven mutually touching infinite circular cylinders of equal radius as Problem~7 of his monograph \cite[p.~20]{Littlewood1968}. Ogilvy also included the problem in his collection of unsolved problems for amateur mathematicians \cite[pp.~60--61, 153]{Ogilvy1962}.

The six-touching-cigarette puzzle appeared in Gr\"atzer's Hungarian puzzle collection \emph{R\'ebusz} \cite{Gratzer1935}.
Gardner presents finite-cylinder counterparts in the form of six- and seven-touching-cigarette puzzles \cite[pp.~110--115]{Gardner1988}. These finite puzzles are distinct from the infinite-cylinder problem, in which there are no end faces on which contacts can occur.

Brass, Moser, and Pach discuss a configuration of six mutually touching infinite cylinders in their survey of discrete geometry problems \cite[p.~98]{BrassMoserPach2005}. Bezdek established the historical upper bound of 24 for congruent infinite cylinders \cite{Bezdek2005}. Ambrus and Bezdek showed that a specific proposed arrangement of eight congruent cylinders did not realize all pairwise contacts; this did not rule out all arrangements of eight \cite{AmbrusBezdek2008}.

Boz\'oki, Lee, and R\'onyai found and certified two configurations of seven congruent infinite cylinders at a fixed angle of $90^\circ$, using both alpha theory and the interval Krawczyk method \cite{BozokiLeeRonyai2015}. Their preprint \cite{blr} gives the sum-of-squares model used here. The difference from fixed-parameter certification is that we prove existence and regularity uniformly on an interval and verify that the local certificates track the same branch.

Georgiev, G{\'o}mez-Serrano, Tao and Wagner \cite{GeorgievGomez-SerranoTaoWagner2026} used AlphaEvolve to find a configuration of seven mutually touching congruent infinite cylinders.

Pikhitsa studied a periodic network of contacting cylinders whose remaining degree of freedom is a uniform change of scale, with implications for auxetic materials \cite{Pikhitsa2004}. In contrast, our cylinders have fixed radii and the parameter changes an angle. Pikhitsa and Pikhitsa used chirality and ring matrices to classify pairwise-contact configurations \cite{pikhitsa2017symmetry}. That topological perspective is complementary to the local geometric regularity proved here.

The main contribution of the present work is not merely the existence of infinitely many configurations, but the rigorous certification of a single regular solution branch over an angle interval spanning nearly the entire range from $0^\circ$ to $180^\circ$. In particular, the certification establishes that the configurations obtained near the two extremes are connected through a continuous family of pairwise tangent cylinders, without encountering a singularity of the configuration Jacobian.

\section{Statement and scope}
\begin{theorem}\label{thm:main}
There exists a real-analytic one-parameter family of configurations of seven pairwise tangent infinite cylinders of radius one, parametrized by the angle $\phi\in[0.001^\circ,179.999^\circ]$ between the first two oriented axes. In the coordinate gauge below, the configuration Jacobian $D_xF$ is invertible along this family, with $c=\cot\phi$. Near each point of the family, the gauge-fixed solution set is one-dimensional.
\end{theorem}
The certification is local in configuration space and uniform in the parameter. It neither classifies other branches nor asserts that the whole real solution set is smooth. Axis labels and direction signs are retained for the computation; reversing one of the five unit vectors represents the same geometric line, and these discrete choices add no continuous degrees of freedom.

\section{Polynomial model}
An oriented axis is written $p_i+\R d_i$. Following equations (1)--(3) of \cite{blr}, take
\begin{align*}
 p_1&=(0,0,-1), &d_1&=(1,0,0), \\
 p_2&=(0,0, 1), &d_2&=(c,1,0), \\
 p_i&=(x_i,y_i,0), &d_i&=(t_i,u_i,v_i),\qquad i=3,\ldots,7.
\end{align*}
The first pair's cross product is $(0,0,1)$; its common perpendicular has length two. For a nearby geometric configuration the common perpendicular of this nonparallel pair fixes the two distinguished footpoints, their midpoint fixes the origin, and the first axis and common perpendicular fix the frame up to discrete choices. The second direction is rescaled so its second component equals one. The branch with $v_i\ne 0$ has a unique intersection of each remaining axis with $z=0$. Thus these coordinates remove the six rigid-motion degrees of freedom locally. Since $d_1\cdot d_2/\|d_2\|=c/\sqrt{1+c^2}$, we obtain $c=\cot\phi$ for $0<\phi<\pi$.

For every pair except $(1,2)$, put $w_{ij}=d_i\times d_j$, $a_{ij}=p_i-p_j$, and $q_{ij}=a_{ij}\cdot w_{ij}$. Define
\begin{equation}\label{eq:contact}
 f_{ij}=q_{ij}^2-4(w_{ij}\cdot w_{ij}).
\end{equation}
This is the compact form of equations (4)--(6) of \cite{blr}. For example, $q_{1j}=y_jv_j-u_j$ and $\|w_{1j}\|^2=u_j^2+v_j^2$; for $(2,j)$ the corresponding expressions are $(cy_j-x_j)v_j+cu_j-t_j$ and $(1+c^2)v_j^2+(cu_j-t_j)^2$. For $i,j\ge 3$, the scalar triple product is $(x_i-x_j)(u_iv_j-v_iu_j)+(y_i-y_j)(v_it_j-t_iv_j)$, giving the polynomial in (6) on expansion. In each case where $w_{ij}\ne 0$, the line distance is $\abs{q_{ij}}/\|w_{ij}\|$. Distance two is equivalent to external tangency of the unit cylinders: their common perpendicular attains the minimum distance, its midpoint lies on both boundaries, and the distance bound precludes interior overlap.

The last five rows, exactly equation (7) of \cite{blr}, are
\begin{equation}\label{eq:normalization}
 n_i=t_i^2+u_i^2+v_i^2-1=0,\qquad i=3,\ldots,7.
\end{equation}
No condition on $t_i+u_i+v_i$ is used. In particular, crossing the zero set of this sum is not by itself a coordinate singularity. Write $F(x,c)=0$ for the resulting square system at each fixed $c$. The vector $x\in\R^{25}$ lists $(x_i,y_i,t_i,u_i,v_i)$ in order of increasing $i$. The rows list the twenty pairs in lexicographic order, omitting $(1,2)$, followed by the five norm equations.

For reproducibility, the derivative of a contact row in an arbitrary variation is
\begin{align*}
 \delta w&=\delta d_i\times d_j+d_i\times\delta d_j,\\
 \delta q&=(\delta p_i-\delta p_j)\cdot w+a_{ij}\cdot\delta w,\\
 \delta f_{ij}&=2q_{ij}\,\delta q-8w_{ij}\cdot\delta w.
\end{align*}
The norm row has variation $2d_i\cdot\delta d_i$. The $c$ column uses $\delta d_2=(1,0,0)$; all other variations in that column vanish.

\section{Local certificates}\label{sec:cell}
Krawczyk introduced Newton-type methods for enclosing zeros with rigorous error bounds \cite{Krawczyk1969}. Here we use a parametric version: a single enclosure establishes a zero for every parameter in a closed interval.
A cell consists of a closed interval $P=[a,b]$, a reference parameter $m\in P$, a point $z\in\R^{25}$, a predictor slope $s\in\R^{25}$, positive radii $r$, and a real matrix $R$. Set
\[
 Z(c)=z+s(c-m),\qquad Y=\prod_i[-r_i,r_i],\qquad X(c)=Z(c)+Y.
\]
Here $R$ is numerically chosen, but the checker does not assume its invertibility or accuracy. Let brackets denote interval enclosures formed by outward rounding. Compute $A$ enclosing $D_xF(x,c)$ for $c\in P$, $x\in X(c)$, and $G$ enclosing the full derivative $D_{(x,c)}F(Z(c),c)$ on $P$. Natural interval evaluation on the rectangular hull is sufficient. To reduce dependency in the residual, use the mean-value enclosure
\begin{equation}\label{eq:residual}
 g= [F(z,m)] + \bigl(G(s,1)^\top\bigr)(P-m).
\end{equation}
Indeed the segment from $m$ to any $c\in P$ lies in $P$ and the derivative along it is $D_{(x,c)}F(Z(c),c)(s,1)^\top$. At a singleton parameter the independent checker may instead evaluate the residual directly at its enclosed center.

Set $M=I-RA$. If $M_{ij}=[l_{ij},u_{ij}]$, let $U_{ij}=\max(\abs{l_{ij}},\abs{u_{ij}})$ and round $T_i=\sum_j U_{ij}r_j$ upward. Form
\begin{equation}\label{eq:checks}
 K_i=(-Rg)_i+[-T_i,T_i],\qquad T_i<r_i,\qquad K_i\subset(-r_i,r_i).
\end{equation}
All inequalities are strict. Also require that for each pair some component of the interval $w_{ij}$ excludes zero, and that each of the five interval $v_i$ excludes zero, on the entire cell. These last tests prevent spurious polynomial roots from parallel axes or failure of the chosen coordinate chart.

\begin{lemma}\label{lem:cell}
If a cell passes these tests, every $c\in P$ has exactly one root in $X(c)$, it lies in $Z(c)+K$, and its configuration Jacobian is invertible.
\end{lemma}
\begin{proof}
For fixed $c$ consider $H_c(y)=y-RF(Z(c)+y,c)$ on $Y$. The componentwise mean-value bound gives $H_c(Y)\subseteq K\subset\operatorname{int}Y$. With the weighted norm $\|y\|_r=\max_i\abs{y_i}/r_i$, its derivative has norm at most $\max_i T_i/r_i<1$. This gives a unique fixed point by the contraction principle. For every $x\in X(c)$, the same norm bound implies via the Neumann series that $RD_xF(x,c)$ is invertible. Both factors are square, so $R$ and $D_xF(x,c)$ are invertible. Fixed points of $H_c$ are therefore exactly the roots in the box.
\end{proof}

\section{Joining the cells and obtaining a real-analytic branch}
Let adjacent cells have the same endpoint $c_*$ as exact numbers. At this parameter, run the enclosure calculation for a singleton on at least one side; call the resulting physical-coordinate enclosure $B_*$. Check, by interval subtraction, that
\begin{equation}\label{eq:join}
 B_*-Z_{\rm other}(c_*)\subset\operatorname{int}Y_{\rm other}.
\end{equation}
The enclosed root from the first cell is then also a root in the second cell, so uniqueness makes the two roots identical. One direction of containment suffices; mere intersection of boxes would not suffice. 

The map $F$ is polynomial in $(x,c)$ and hence real analytic. Fix a certified root $(x_0,c_0)$. By Lemma~\ref{lem:cell}, $D_xF(x_0,c_0)$ is invertible. The real-analytic implicit function theorem therefore gives a unique local real-analytic graph $x=\xi(c)$ through this point that describes all nearby solutions.

Since $x_0$ lies strictly inside $X(c_0)$ and both $\xi$ and the box center $Z$ are continuous, $\xi(c)$ remains inside $X(c)$ for nearby parameters in the cell. Uniqueness in the cell identifies this graph with the certified roots. At a join, the common root lies in the interiors of both boxes, so the same local analytic graph describes the certified roots on both sides. The local graphs thus define a single real-analytic branch. At an endpoint, real analyticity means that the branch is locally the restriction of an analytic graph defined on an open neighborhood.

\section{Witness generation and independent verification}
\paragraph{Generation.} The initial point at $c=0$ is a rounded copy of the $90^\circ$ numerical solution in \cite{appendix}. An ordinary floating-point Newton iteration supplies $z$ at each proposed center. The generator sets $R$ to the computed inverse of $D_xF$ there and $s=-R\partial_cF$ there. The radii are proposed from a weighted residual estimate. In the implementation, with $h=\max(m-a,b-m)$ and $G$ evaluated along the predictor (using $[-h,h]$ for its offset), the radius proposal is the componentwise maximum of $2.5h\,\operatorname{mag}(R(G(s,1)^\top))$ and $2\cdot10^{-11}(1+\abs{z})$, where $\operatorname{mag}$ is the maximum absolute interval endpoint. This is a heuristic, not a proof condition. The generator's interval filter rounds each binary64 interval operation outward with \verb|nextafter|. The next cell starts at the accepted endpoint, with its prediction as the Newton starting point. A failed solve, cell test, or join halves the trial step; an accepted step increases the next trial step by a factor of 1.35. New cells can be added at either end. The mathematical proof uses only the accepted records, not the Newton history or the generator's floating-point arithmetic.

\paragraph{Witness format.} The certificate is UTF-8 JSON Lines, optionally gzip-compressed. Each nonblank line contains a cell in increasing parameter order with keys \verb|p|, \verb|z|, \verb|s|, \verb|r|, and \verb|R|. The first is $[a,b,m]$; the vectors have length 25; the matrix has 25 rows of length 25, matching the row and column conventions above. JSON floating-point values denote the exact binary64 values recovered by round-to-nearest parsing, not the exact rational represented by the printed decimal. The supplied checker converts each parsed value to its exact rational representation before performing any proof arithmetic. The hash is SHA-256 of the uncompressed bytes. A hash identifies a witness; it does not verify it.

\paragraph{Independent arithmetic.} The separate checker neither imports the generator nor requires NumPy, Newton iterations, a numerical inverse, or any source PDF. It reimplements the polynomial and its derivative with sparse variations and encloses all input values on the grid $2^{-96}\mathbb Z$. An interval is encoded by its two integer endpoint numerators. Addition and subtraction use exact integer operations. In multiplication the minimum and maximum of the four integer endpoint products are divided by $2^{96}$ with floor and ceiling respectively. Any non-grid input value is enclosed by floor and ceiling when decoded. The contraction sums use upper bounds for the radii; the strict inequalities compare with lower bounds for them. The checker validates cell ordering, common endpoints, the geometric nondegeneracy tests, both strict tests in \eqref{eq:checks}, and at least one direction of \eqref{eq:join} at every join. Its only floating-point operations are decoding binary64 witness values, checking the sign of parsed radii, and printing readable endpoints; the enclosure calculations themselves use integer arithmetic. The exact $c$ endpoints are compared to any user-requested rational coverage bounds.

\section{Certified parameter and angle ranges}
\begin{proof}[Proof of Theorem~\ref{thm:main}]
The independently checked chain reported in Table~\ref{tab:runs} covers the entire interval $[-57300,57300]$: its outer binary64 endpoints bracket these integer bounds, and consecutive cells share exact endpoints. By Lemma~\ref{lem:cell} and the joining argument of Section~5, the certified roots form a single real-analytic branch over the required parameter range, with $D_xF$ invertible throughout. The geometric checks ensure that these roots represent pairwise tangent cylinders. The implicit function theorem gives the local dimension claim.

To convert the parameter bounds to angles, let $\varepsilon=\pi/180000$ radians, corresponding to $0.001^\circ$. Since $\tan t>t$ for $0<t<\pi/2$ and $\pi>3.1415$, we have
\[
 0<\cot\varepsilon<\frac{1}{\varepsilon}=\frac{180000}{\pi}
 <\frac{180000}{3.1415}<57300.
\]
Since $\cot$ is strictly decreasing on $(0,\pi)$ and $\cot(\pi-\varepsilon)=-\cot\varepsilon$, it follows that
\[
 \{\cot\phi : \varepsilon\leq\phi\leq\pi-\varepsilon\}
 =[-\cot\varepsilon,\cot\varepsilon]\subset(-57300,57300).
\]
Thus for every $\phi\in[0.001^\circ,179.999^\circ]$ the configuration is given by $x=\xi(\cot\phi)$. This composition is real analytic because $\sin\phi$ does not vanish on the stated interval. With $\phi$ measured in radians, $dc/d\phi=-1/\sin^2\phi\ne0$, so the change of parameter preserves regularity.
\end{proof}

We restrict our claim to $[0.001^\circ,179.999^\circ]$; the integer bounds on $c$ are used only to certify coverage of this angle interval.

\begin{table}[ht]
\centering
\begin{tabular}{rrrll}
\toprule
$c_{\rm lo}$ & $c_{\rm hi}$ & Cells & Joins & SHA-256 prefix \\
\midrule
$-57300.0$ & $57300.0$ & 73131 & 73130 & \texttt{1077184a66e2} \\

\bottomrule
\end{tabular}
\caption{Independently verified chains. Endpoint columns display the shortest round-trip decimal forms of the binary64 witness values. Full hashes are in the JSON reports.}\label{tab:runs}
\end{table}

The certificate files are available from the authors.

An animation is available at \url{https://nextcloud.sztaki.hu/s/4qk7ZZmp79cWNWD}
and
\url{https://www.youtube.com/watch?v=RsFyVQN6RAI}

\begin{figure}[ht]
\centering
\includegraphics[width=\textwidth]{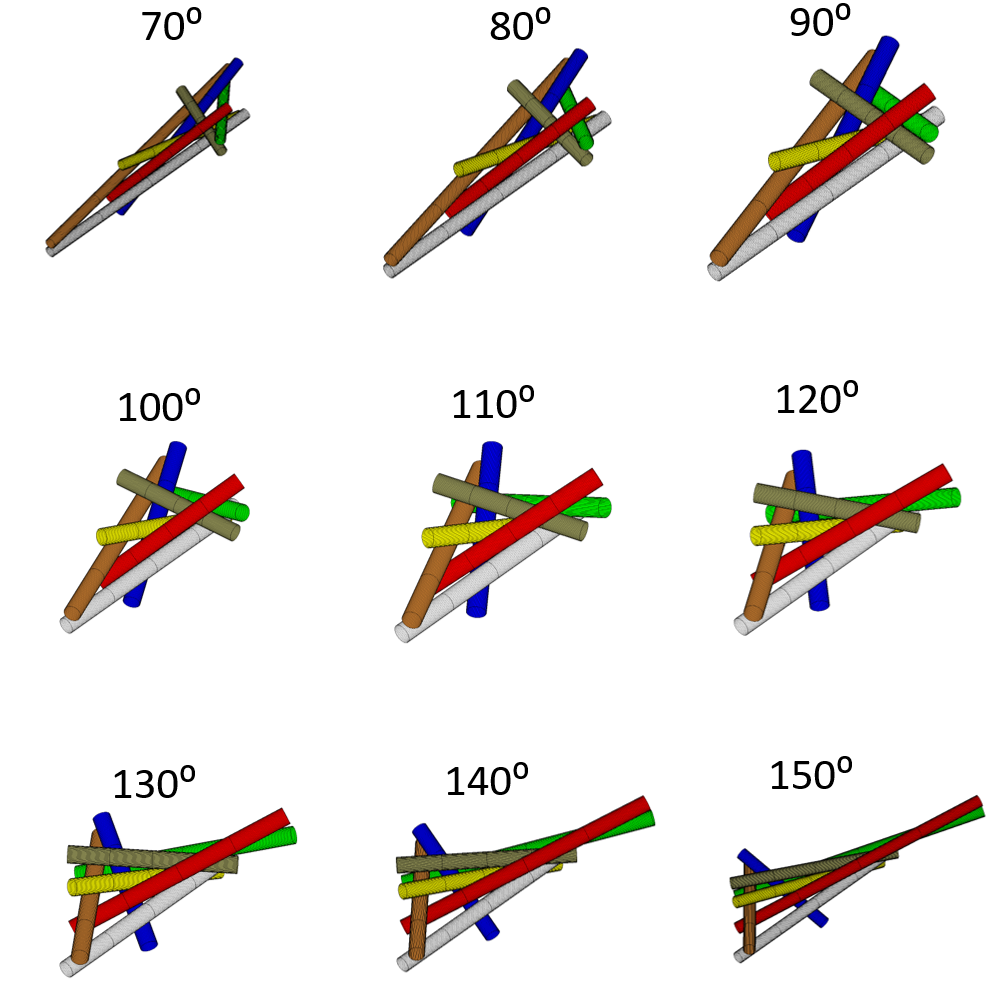}
\caption{Nine configurations on the certified branch.}\label{fig:9members}
\end{figure}

\begin{figure}[ht]
\centering
\includegraphics[width=\textwidth]{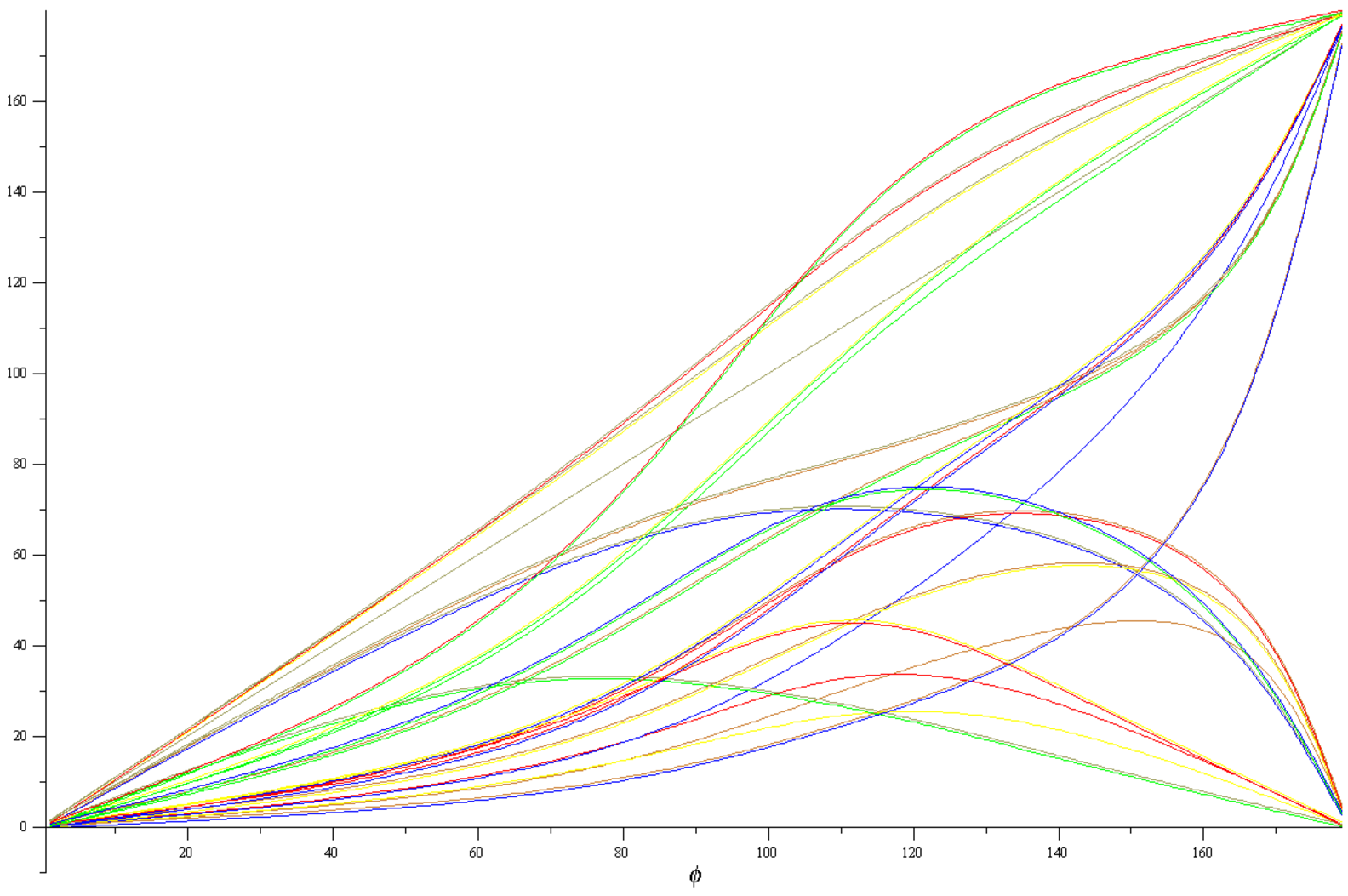}
\caption{Pairwise angles between the oriented axes as functions of the angle $\phi$ between the first two oriented axes.}\label{fig:pairwiseangles}
\end{figure}

\end{document}